\documentclass[11pt,letterpaper,reqno]{amsart}
\usepackage[T1]{fontenc}
\usepackage[utf8]{inputenc}
\usepackage{lmodern}
\usepackage{amsmath,amssymb,amsfonts,mathtools}
\usepackage{microtype}
\usepackage{xcolor}
\usepackage[hidelinks]{hyperref}
\newif\ifshowrevisions
\showrevisionsfalse
\DeclareRobustCommand{\revisioncolor}{\ifshowrevisions\color{red}\fi}
\DeclareRobustCommand{\rev}[1]{{\revisioncolor #1}}

\allowdisplaybreaks[2]
\newtheorem{theorem}{Theorem}[section]
\newtheorem{lemma}[theorem]{Lemma}
\newtheorem{proposition}[theorem]{Proposition}
\newtheorem{corollary}[theorem]{Corollary}
\theoremstyle{remark}

\newcommand{\cP}{\mathcal{P}}
\newcommand{\cB}{\mathcal{B}}
\newcommand{\N}{\mathbb{N}}
\newcommand{\C}{\mathbb{C}}
\newcommand{\T}{\mathbb{T}}
\newcommand{\supp}{\operatorname{supp}}
\newcommand{\mon}{\mathrm{mon}}
\newcommand{\gl}{\operatorname{gl}}

\newcommand{\id}{\operatorname{id}}
\newcommand{\vtheta}{\vartheta}
\newcommand{\norm}[1]{\left\lVert#1\right\rVert}

\title[Degree and Support Size for Polynomials - Part I]{Degree and Support Size for Polynomials - \\ Part I: $\ell_p$-Spaces}
\author[Defant]{A.~Defant}
\address{Institut f\"ur Mathematik, Carl von Ossietzky Universit\"at,
26111 Oldenburg, Germany}
\email{defant@mathematik.uni-oldenburg.de}

\author[Galicer]{D.~Galicer}
\address{Universidad Torcuato Di Tella. Departamento de Matem\'atica y
Estad\'istica. IMAS-CONICET. Av. Figueroa Alcorta 7350 (1428),
Buenos Aires, Argentina}
\email{dgalicer@utdt.edu}

\author[Masty{\l}o]{M.~Masty{\l}o}
\address{Faculty of Mathematics and Computer Science, Adam Mickiewicz
University, Pozna{\'n}, Uniwersytetu Pozna{\'n}skiego 4,
61-614 Pozna{\'n}, Poland}
\email{mieczyslaw.mastylo@amu.edu.pl}

\begin{document}

\begin{abstract}
We study two natural classes of polynomials: those of total degree 
at most $d$ and those whose monomials involve at most $d$ distinct 
variables. We show that, on every finite-dimensional complex Banach 
lattice, the Bohr radii of these two classes are equivalent up to 
absolute constants, even when arbitrarily high powers of the variables 
are allowed. Both radii are determined by the monomial unconditionality 
constants of squarefree polynomial spaces. For $\ell_p^n$, we obtain 
explicit estimates and show that the order of the classical Bohr 
radius is already attained when $d$ is of logarithmic order in $n$ 
for $p>1$, whereas for $p=1$ the radii are of constant order for all $d$.
We also establish two extensions of the Gordon--Lewis bridge, 
relating the Gordon--Lewis constants of polynomial spaces to the 
absolute projection constants of lower-level spaces. For polynomials 
with bounded coordinate exponents on $\ell_p^n$, these results allow 
us to determine, up to factors exponential in $d$, the orders of the 
absolute projection, Gordon--Lewis, and unconditionality constants 
for the entire range $1\le p\le\infty$.
\end{abstract}


\maketitle

\begingroup\small
\tableofcontents
\endgroup

\section{Introduction}

Let $r_1,\ldots,r_d$ be positive integers. The monomials $z_1\cdots z_d$ and $z_1^{r_1}\cdots z_d^{r_d}$ involve the same variables. Yet dilation by $\rho$ multiplies the first by $\rho^d$ and the second by $\rho^{r_1+\cdots+r_d}$. This distinction matters in Bohr's problem, which asks for the largest dilation factor for which the sum of the absolute Taylor monomials of a bounded holomorphic function is dominated by its supremum norm. If only the number of variables in each monomial is prescribed, terms on a single support level can occur at every sufficiently large ordinary degree. How much does admitting these higher powers affect the radius?

Write $p'$ for the conjugate exponent, with $1'=\infty$ and $\infty'=1$, and put $\vtheta_p=\min\{1/p',1/2\}$. Following the work of Boas and Khavinson, Aizenberg, and Boas~\cite{BoasKhavinson,Aizenberg,Boas}, Defant and Frerick~\cite{DefantFrerick} determined the asymptotic order of the full-ball radius
\begin{equation}\label{eq:classical-bohr}
 K(B_{\ell_p^n})\asymp_p\left(\frac{\log n}{n}\right)^{\vtheta_p},
 \qquad n\ge3.
\end{equation}
The preceding result for $p=\infty$ was established by Defant, Frerick, 
Ortega-Cerd\`a, Ouna\"ies, and Seip~\cite{DefantFrerickOrtegaCerdaOunaiesSeip2011}
using the hypercontractive Bohnenblust--Hille inequality. The precise asymptotic constant 
was subsequently determined by Bayart, Pellegrino, and 
Seoane-Sep\'ulveda~\cite{BayartPellegrinoSeoane}. In contrast, for 
$p\neq\infty$, this approach based on summability inequalities is no 
longer available, and one needs to resort to techniques from the local 
theory of Banach spaces, most notably what is now known as the 
Gordon--Lewis bridge.

To see which monomials account for~\eqref{eq:classical-bohr}, we study the radius as a function of the largest allowed degree or support size. The link with local Banach space theory is particularly direct for an $m$-homogeneous space. Taking the $m$th root of the reciprocal of its monomial unconditionality constant gives its Bohr radius. A support level may contain several homogeneous components. We show that its radius is nevertheless determined, up to absolute constants, by its squarefree part.

\medskip
\noindent\textit{The two gradings.}
Let $X=(\C^N,\norm\cdot_X)$ be a finite-dimensional complex Banach lattice with its coordinate lattice structure. For $\alpha\in\N_0^N$, write $z^\alpha=\prod_{j=1}^N z_j^{\alpha_j}$, $|\alpha|=\sum_{j=1}^N\alpha_j$, and $\supp\alpha=\{j:\alpha_j>0\}$. For an integer $q\ge2$, define the following spaces with the supremum norm on $B_X$:
\begin{align*}
 \cP_{d,q}(X)&=\operatorname{span}\{z^\alpha: |\alpha|=d,\ \alpha_j<q\text{ for all }j\},\\
 \cB_{d,q}(X)&=\operatorname{span}\{z^\alpha: |\supp\alpha|=d,\ \alpha_j<q\text{ for all }j\}.
\end{align*}
Replacing equality by $\le d$ gives $\cP_{\le d,q}(X)$ and $\cB_{\le d,q}(X)$. The level zero consists of constants in both gradings. The convention $q=\infty$ allows all coordinate exponents, and $\cP_m(X)=\cP_{m,\infty}(X)$ denotes the full $m$-homogeneous space. At $q=2$ every monomial is squarefree, so its ordinary degree equals its support size. For finite $q>2$ a monomial on support level $d$ can have any ordinary degree between $d$ and $(q-1)d$.

\medskip
\noindent\textit{Local invariants and squarefree reduction.}
Let $\lambda(E)$, $\gl(E)$, and $\chi(E)$ denote the absolute projection constant, the Gordon--Lewis constant, and the infimum of the unconditionality constants over all bases of $E$. For a monomial space we write $\chi_{\mon}(E)$ for the unconditionality constant of its monomial basis. In the estimates below, $A\asymp_{p,q}^d B$ means $C_{p,q}^{-d}B\le A\le C_{p,q}^{d}B$, uniformly in $n$ and $d$. Without the superscript, the comparison factors depend only on the indicated parameters.

\begin{theorem}[Local invariants]\label{thm:main-local}
Let {\revisioncolor $q\ge2$ be a finite integer}, $1\le p\le\infty$, and $1\le d\le n$. If $E$ is any of $\cP_{d,q}(\ell_p^n)$, $\cB_{d,q}(\ell_p^n)$, $\cP_{\le d,q}(\ell_p^n)$, or $\cB_{\le d,q}(\ell_p^n)$, then
\[
\lambda(E)\asymp_{p,q}^{d}\left(\frac nd\right)^{d\vtheta_p},\quad
\gl(E)\asymp_{p,q}^{d}\chi(E)\asymp_{p,q}^{d}\chi_{\mon}(E)\asymp_{p,q}^{d}\left(\frac nd\right)^{(d-1)\vtheta_p}.
\]
\end{theorem}

For ordinary degree, the orders in Theorem~\ref{thm:main-local} are substantially covered by the estimates for index sets containing squarefree monomials in~{\revisioncolor \cite[Sections~2--3]{LocalConstants}}. That work also supplies the homogeneous Gordon--Lewis inequality from which we start. Its upper bound involves the norm of the projection from the full homogeneous space onto the chosen monomials. For the coordinate cap $\alpha_j<q$, we factor this projection through a squarefree projection on a larger lattice. At fixed support size the problem is different. In each homogeneous part we retain one power of every occupied coordinate and estimate the remaining powers by a Cauchy coefficient bound. The resulting squarefree polynomial has degree equal to the original support size, regardless of the original degree.

These two constructions give the following inequalities on every $N$-dimensional complex Banach lattice:
\begin{equation}\label{eq:intro-bridges}
\begin{aligned}
 \gl(\cP_{d,q}(X))&\le C_q^d\lambda(\cP_{d-1,q}(X))
     &&(1\le d\le N(q-1)),\\
 \gl(\cB_{d,q}(X))&\le C_q^d\lambda(\cP_{d-1,2}(X))
     &&(1\le d\le N).
\end{aligned}
\end{equation}
In the second inequality the space on the right is squarefree for every $q$. To obtain the projection upper bounds on $\ell_p^n$ for $p<2$, we estimate each normalized monomial pointwise by a multiple of the squarefree monomial on the same support. This permits summation by support size under geometric hypotheses on the lattice ball. For $p\ge2$ the dimension bound for projection constants suffices. In both ranges the squarefree subspaces provide the lower estimates.

\medskip
\noindent\textit{Restricted Bohr radii.}
For $J\subset\N_0^N$, let $H^\infty_J(B_X)$ consist of the bounded holomorphic functions on the open unit ball whose Taylor coefficients vanish outside $J$. Their Bohr radius is
\begin{equation}\label{eq:def-bohr}
 K(B_X,J)=\sup\left\{\rho\in(0,1]:\
 \begin{gathered}
 \displaystyle\sum_{\alpha\in J}|c_\alpha(f)z^\alpha|\le\norm f_\infty\\[-2pt]
 \text{for every }f\in H^\infty_J(B_X)\text{ and }z\in\rho B_X
 \end{gathered}\right\}.
\end{equation}
Here $K(B_X)=K(B_X,\N_0^N)$. We write $K(\cP_{\le d,q}(X))=K(B_X,J^P_{\le d,q})$ and $K(\cB_{\le d,q}(X))=K(B_X,J^B_{\le d,q})$, where
\begin{align*}
 J^P_{\le d,q}&=\{\alpha\in\N_0^N:|\alpha|\le d,\ \alpha_j<q\text{ for all }j\},\\
 J^B_{\le d,q}&=\{\alpha\in\N_0^N:|\supp\alpha|\le d,\ \alpha_j<q\text{ for all }j\}.
\end{align*}
The same convention applies to exact levels. Finite polynomials suffice to test~\eqref{eq:def-bohr}, even when $J$ is infinite, as recalled in Section~\ref{sec:bohr}.

\begin{theorem}[Bohr radii]\label{thm:main-bohr}
For $q\in\{2,3,\ldots\}\cup\{\infty\}$, $1\le p\le\infty$, and $1\le d\le n$,
\[
K(\cP_{\le d,q}(\ell_p^n))\asymp_p
K(\cB_{\le d,q}(\ell_p^n))\asymp_p
\min_{1\le k\le d}\left(\frac{k}{n}\right)^{\vtheta_p(1-1/k)}.
\]
\end{theorem}

\begingroup\revisioncolor
The equivalence of the two restricted Bohr radii is not specific to $\ell_p^n$. In fact, Theorem~\ref{thm:bohr-lattice} establishes a squarefree characterization on every $N$-dimensional complex Banach lattice $X$: for $1\le d\le N$ and $q\in\{2,3,\ldots\}\cup\{\infty\}$,
\[
K(\cP_{\le d,q}(X))\asymp K(\cB_{\le d,q}(X))\asymp
\min_{1\le k\le d}\chi_{\mon}(\cP_{k,2}(X))^{-1/k},
\]
with absolute comparison constants. Thus both radii are determined, up to absolute constants, by the squarefree levels, even when the positive coordinate exponents are unrestricted.

The key observation is that the cost of passing from an $m$-homogeneous polynomial of support size $k$ to the squarefree $k$th level grows at most exponentially in $m$. Dilation absorbs this cost even when $m$ is unbounded. The estimates on $\ell_p^n$ in Theorem~\ref{thm:main-bohr} then follow from the known squarefree asymptotics.
\endgroup

{\revisioncolor For $p>1$, the explicit comparison expression in Theorem~\ref{thm:main-bohr} attains its minimum over $1\le k\le n$ at $k_n=\log n-\log\log n+O(1)$. Up to this level the restricted radii have order $(d/n)^{\vtheta_p(1-1/d)}$, and from $k_n$ onwards they have the full-ball order in~\eqref{eq:classical-bohr}. More generally, this full-ball order is already attained for $d\ge c\log n$ with any fixed $c>0$ (with comparison constants allowed to depend on $c$). Thus the transition concerns a logarithmic scale, not an exact threshold for the radii themselves. For $p=1$ the radii have constant order throughout.}

All these radii use the analytic supremum norm. The support-sensitive estimates on Hamming schemes in~\cite{SupportSensitive} concern suprema on products of finite cyclic groups. The distinction is already visible for squarefree polynomials on the Boolean cube, as we discuss at the end of Section~\ref{sec:bohr}.

The lattice inequalities also provide a starting point for the corresponding questions on Lorentz balls. At the critical Hilbert exponent the geometry requires estimates beyond those used here on $\ell_p^n$. We will address these questions in the companion paper \emph{Degree and Support Size for Polynomials - Part II: Lorentz Sequence Spaces}.

Section~\ref{sec:bridges} proves the two Gordon--Lewis inequalities. Section~\ref{sec:local} establishes the pointwise projection estimate and passes from exact levels to sums of levels by coordinate erasures. {\revisioncolor Section~\ref{sec:bohr} establishes the equivalence and squarefree characterization of both restricted Bohr radii on arbitrary finite-dimensional complex Banach lattices and derives their asymptotic orders and logarithmic transition on $\ell_p^n$.}

\section{Gordon--Lewis bridges}\label{sec:bridges}
\subsection{The homogeneous input}
Let $X=(\C^N,\norm\cdot_X)$ be a complex Banach lattice, and for a finite $J\subset\N_0^N$ write
\[
\cP_J(X)=\left\{\sum_{\alpha\in J}a_\alpha z^\alpha:a_\alpha\in\C\right\},
\qquad \norm P=\sup_{z\in B_X}|P(z)|.
\]
The monomial unconditional basis constant is characterized by
\begin{equation}\label{eq:mon-characterization}
\chi_{\mon}(\cP_J(X))=\sup_{\norm P\le1}\sup_{z\in B_X}
\sum_{\alpha\in J}|a_\alpha z^\alpha|,
\qquad P(z)=\sum_{\alpha\in J}a_\alpha z^\alpha.
\end{equation}
Indeed, in the definition of $\chi_{\mon}$ the coefficients may be multiplied by independent unimodular scalars, which can be chosen to align the summands at any fixed point. We use $\lambda$, $\gl$, and $\chi$ for the absolute projection, Gordon--Lewis, and unconditional basis constants. Their definitions and operator-ideal properties can be found in~\cite[Sections~1--2]{LocalConstants}. {\revisioncolor In particular, $\lambda(E)=\gamma_\infty(\id_E)$ for finite-dimensional $E$, where $\gamma_\infty$ denotes the $L_\infty$-factorization norm.} If $F$ is the range of a projection $Q:E\to F$, the ideal property gives
\begin{equation}\label{eq:ideal-projection}
\lambda(F)\le\norm Q\lambda(E),\qquad \gl(F)\le\norm Q\gl(E).
\end{equation}
For a monomial index set of maximum ordinary degree $M$, the comparison of~\cite[Theorem~2.5]{LocalConstants} is
\begin{equation}\label{eq:gl-chain}
\gl(\cP_J(X))\le\chi(\cP_J(X))\le\chi_{\mon}(\cP_J(X))\le2^M\gl(\cP_J(X)).
\end{equation}

Two further results from~\cite{LocalConstants} will be used locally. First, the squarefree monomial projection has norm at most $\kappa^M$, where $\kappa$ is the universal constant in~\cite[Theorem~2.3]{LocalConstants}:
\begin{equation}\label{eq:sq-proj}
\norm{Q_{\mathrm{sq}}:\cP_J(X)\longrightarrow
\cP_{J\cap\{0,1\}^N}(X)}\le\kappa^M.
\end{equation}
Second, for $J\subset\Lambda(m,N)=\{\alpha\in\N_0^N:|\alpha|=m\}$, the homogeneous bridge~\cite[Theorem~2.6, first assertion]{LocalConstants} reads
\begin{equation}\label{eq:homogeneous-gl-input}
\gl(\cP_J(X))\le e\,\norm{Q_J:\cP_m(X)\to\cP_J(X)}\,
\lambda(\cP_{J^\flat}(X)),
\end{equation}
where $J^\flat=\{\beta\in\Lambda(m-1,N):\beta+e_j\in J\ \text{for some }j\}$. The first estimate controls the cap projection below, while the second shows exactly why its norm must be estimated on the \emph{full} homogeneous space.

\subsection{The coordinatewise exponent cap and the ordinary-degree bridge}
The homogeneous result~\eqref{eq:homogeneous-gl-input} involves the norm of a monomial projection \emph{defined on the entire full homogeneous space}. Merely knowing that $\cP_{d,q}(X)$ is a monomial subspace of $\cP_d(X)$ would not control this norm. We therefore first establish the required uniform projection estimate. The argument uses the squarefree projection from~\cite[Theorem 2.3]{LocalConstants}; the cloning construction and the reduction to the exponent cap are given in full.

\begin{lemma}[Coordinatewise exponent-cap projection]\label{lem:cap-projection}
For every integer $q\ge2$ there is $A_q\ge1$ such that, for every finite-dimensional complex Banach lattice $X$ and every $d\ge1$, the canonical monomial projection
\[
Q_q:\cP_d(X)\longrightarrow\cP_{d,q}(X),\qquad
Q_q\bigg(\sum_{|\alpha|=d}a_\alpha z^\alpha\bigg)
=\sum_{\substack{|\alpha|=d\\0\le\alpha_j\le q-1\ \forall j}}a_\alpha z^\alpha,
\]
satisfies $\norm{Q_q}\le A_q^d$, independently of $d$, $\dim X$, and the lattice norm.
\end{lemma}
\begin{proof}
{\revisioncolor For $q=2$ the assertion is precisely the squarefree projection estimate~\eqref{eq:sq-proj}.} Fix $q$ and set $r=q-1$. Factor the truncated exponential polynomial over $\C$:
\[
h_r(t)=\sum_{j=0}^r\frac{t^j}{j!}=\prod_{s=1}^r(1+a_st).
\]
Its coefficients give the identities
\begin{equation}\label{eq:cap-symmetric}
j!\,e_j(a_1,\ldots,a_r)=1\qquad(0\le j\le r),
\end{equation}
where $e_j$ denotes the elementary symmetric polynomial. The complex numbers $a_s$ depend only on $q$.

Write $X=(\C^N,\norm\cdot_X)$. Introduce $r$ labelled clones of every coordinate and equip $\C^{N\times r}$ with the lattice norm
\[
\norm y_Y=\left\lVert\big(\max_{1\le s\le r}|y_{i,s}|\big)_{i=1}^N\right\rVert_X.
\]
This defines a finite-dimensional complex Banach lattice $Y$. Consider the linear maps
\[
A:Y\to X,\qquad (Ay)_i=\sum_{s=1}^r a_sy_{i,s},
\qquad
\Delta:X\to Y,\qquad(\Delta x)_{i,s}=x_i.
\]
The lattice property implies
\[
\norm{Ay}_X\le\left(\sum_{s=1}^r|a_s|\right)\norm y_Y,
\qquad\norm{\Delta x}_Y=\norm x_X.
\]
Therefore, for every $d$-homogeneous polynomial $P$ on $X$,
\[
\norm{P\circ A}_{\cP_d(Y)}
\le\left(\sum_{s=1}^r|a_s|\right)^d\norm{P}_{\cP_d(X)}.
\]

Let $Q_{\mathrm{sq}}:\cP_d(Y)\to\cP_{d,2}(Y)$ be the squarefree monomial projection. By~\cite[Theorem 2.3]{LocalConstants}, applied to the complex Banach lattice $Y$, its operator norm is at most $\kappa^d$, with $\kappa$ independent of $Y$ and $d$. We claim the exact operator identity
\begin{equation}\label{eq:cap-factorization}
Q_qP=\bigl(Q_{\mathrm{sq}}(P\circ A)\bigr)\circ\Delta
\qquad(P\in\cP_d(X)).
\end{equation}
Indeed, check this first for the monomial $P(x)=x^\alpha$, $|\alpha|=d$. Its pullback to $Y$ is
\[
(P\circ A)(y)=\prod_{i=1}^N
\left(\sum_{s=1}^r a_sy_{i,s}\right)^{\alpha_i}.
\]
If any $\alpha_i>r$, every term repeats one of the $r$ cloned variables in the $i$th block. The squarefree projection therefore annihilates the entire expansion. Conversely, if every $\alpha_i\le r$, the squarefree terms from the $i$th block use $\alpha_i$ distinct clone labels. For each choice of these labels there are $\alpha_i!$ orderings; after setting $y_{i,s}=x_i$, their total coefficient is
\[
\alpha_i!\,e_{\alpha_i}(a_1,\ldots,a_r)=1
\]
by~\eqref{eq:cap-symmetric}. The blocks are independent, so collapsing all clones recovers exactly $x^\alpha$. This proves~\eqref{eq:cap-factorization} by linearity. Consequently,
\[
\norm{Q_q}\le
\kappa^d\left(\sum_{s=1}^r|a_s|\right)^d\rev{\le} A_q^d,
\qquad A_q:=\max\left\{1,\kappa\sum_{s=1}^r|a_s|\right\}.
\qedhere
\]
\end{proof}

The preceding estimate is needed at precisely one structural step: it makes the general homogeneous Gordon--Lewis theorem of~\cite[Theorem 2.6, first assertion]{LocalConstants} applicable to our exponent-capped index set with an exponential loss depending only on $q$. Its reduced index set must also be identified, as we now do.

\begin{theorem}[Ordinary-degree bridge]\label{thm:ordinary-bridge}
For every integer $q\ge2$ there exists $C_q\ge1$ such that, for every $N$-dimensional complex Banach lattice $X$ and every $1\le d\le N(q-1)$,
\begin{equation}\label{eq:ordinary-gl-bridge}
\gl(\cP_{d,q}(X))\le C_q^d\lambda(\cP_{d-1,q}(X)).
\end{equation}
In particular, this holds throughout the range $1\le d\le N$ of the main asymptotic results.
\end{theorem}
\begin{proof}
Use the index set
\[
J_{N,d,q}=\{\alpha\in\N_0^N:|\alpha|=d,\ \alpha_j\le q-1\text{ for all }j\}.
\]
The reduced index set in~\cite[Theorem 2.6]{LocalConstants} is
\[
J_{N,d,q}^\flat
=\{\beta\in\N_0^N:|\beta|=d-1,\ \beta+e_j\in J_{N,d,q}\text{ for some }j\}.
\]
Every $\beta$ in this shadow has all coordinates at most $q-1$. Conversely, suppose $|\beta|=d-1$ and each $\beta_j\le q-1$. Since $d-1<N(q-1)$, not all coordinates can equal $q-1$. Thus some $\beta_j\le q-2$, so $\beta+e_j\in J_{N,d,q}$. Hence
\begin{equation}\label{eq:cap-shadow}
J_{N,d,q}^\flat=J_{N,d-1,q},
\qquad \cP_{J_{N,d,q}^\flat}(X)=\cP_{d-1,q}(X).
\end{equation}
Now apply the homogeneous Gordon--Lewis bridge~\eqref{eq:homogeneous-gl-input}, which is exactly~\cite[Theorem 2.6, first assertion]{LocalConstants}, to $J=J_{N,d,q}$. Its monomial projection $Q_J:\cP_d(X)\to\cP_{d,q}(X)$ is the exponent-cap projection $Q_q$ of Lemma~\ref{lem:cap-projection}. The lemma and~\eqref{eq:cap-shadow} therefore yield
\[
\begin{aligned}
\gl(\cP_{d,q}(X))
&\le e\,\norm{Q_q}\,\lambda(\cP_{J_{N,d,q}^\flat}(X))\\
&\le e A_q^d\lambda(\cP_{d-1,q}(X))
\le (eA_q)^d\lambda(\cP_{d-1,q}(X)).
\end{aligned}
\]
Thus one may take $C_q=eA_q$. The argument involves no property of $\ell_p^N$; both the imported homogeneous theorem and the new exponent-cap projection hold for every complex Banach lattice.
\end{proof}

\subsection{Squarefree reduction at fixed support size}
For $m\ge k$, the space $\cP_m(X)\cap\cB_{k,\infty}(X)$ consists of $m$-homogeneous polynomials all of whose monomials involve exactly $k$ coordinates.
\begin{lemma}[Squarefree reduction]\label{lem:squarefree}
For every $N$-dimensional complex Banach lattice $X$ and $1\le k\le\min\{m,N\}$,
\begin{equation}\label{eq:squarefree-reduction}
\chi_{\mon}(\cP_m(X)\cap\cB_{k,\infty}(X))\le(4e)^m\chi_{\mon}(\cP_{k,2}(X)).
\end{equation}
\end{lemma}
\begin{proof}
Assign each coordinate independently and uniformly to one of $k$ labelled blocks $A_1,\ldots,A_k$. Empty blocks are permitted. Fix such an assignment and positive integers $r_1+\cdots+r_k=m$. The associated fixed-pattern polynomial is
\[
R(x)=\sum_{i_1\in A_1,\ldots,i_k\in A_k}a_{i_1,\ldots,i_k}\prod_{j=1}^k x_{i_j}^{r_j}.
\]
Here and below, sums over an empty block are zero. For $z\in B_X$ retain one factor of each occupied variable and evaluate all remaining factors at $z$. This gives the squarefree polynomial
\[
Q_z(w)=\sum_{i_1\in A_1,\ldots,i_k\in A_k}a_{i_1,\ldots,i_k}\prod_{j=1}^k z_{i_j}^{r_j-1}w_{i_j}\in\cP_{k,2}(X).
\]
Every monomial in this last sum is distinct. Evaluated at $w=z$, its sum of absolute monomial terms therefore agrees exactly with the corresponding sum for $R$ at $z$.

Let $w_{A_j}$ be the restriction of $w$ to $A_j$, extended by zero. The coefficient of $t_1\cdots t_k$ in
\[
R\left(z+\sum_{j=1}^k t_jw_{A_j}\right)
\]
is $(\prod_{j=1}^k r_j)Q_z(w)$. For $z,w\in B_X$ and $|t_1|=\cdots=|t_k|=1$, the lattice property gives
\[
\left\lVert z+\sum_{j=1}^kt_jw_{A_j}\right\rVert_X\le\norm z_X+\norm w_X\le2.
\]
Since $R$ is $m$-homogeneous, the multivariable Cauchy coefficient formula implies
\begin{equation}\label{eq:cauchy-squarefree}
\norm{Q_z}\le\frac{2^m}{r_1\cdots r_k}\norm R\le2^m\norm R.
\end{equation}
Applying~\eqref{eq:mon-characterization} to $Q_z$ at $w=z$, followed by~\eqref{eq:cauchy-squarefree}, bounds the coefficient sum of $R$ at $z$ by $2^m\chi_{\mon}(\cP_{k,2}(X))\norm R$.

Now let $P(x)=\sum_{|\alpha|=m,\,|\supp\alpha|=k}a_\alpha x^\alpha$. For a fixed labelled partition and pattern $(r_1,\ldots,r_k)$, averaging independent rotations of the blocks against the corresponding character selects precisely such a polynomial $R$; its norm is at most $\norm P$. All its monomials meet every block and, because their support size is $k$, use exactly one coordinate in each block. There are $\binom{m-1}{k-1}$ positive exponent patterns. Moreover, a fixed $k$-element support meets all $k$ labelled blocks with probability $k!/k^k$. Summing the preceding estimate over the patterns and averaging over the assignments therefore yields, for every $z\in B_X$,
\begin{align*}
\sum_{\substack{|\alpha|=m\\|\supp\alpha|=k}}|a_\alpha z^\alpha|
&\le\frac{k^k}{k!}\binom{m-1}{k-1}2^m\chi_{\mon}(\cP_{k,2}(X))\norm P\le(4e)^m\chi_{\mon}(\cP_{k,2}(X))\norm P,
\end{align*}
where we used $k^k/k!\le e^k$, $\binom{m-1}{k-1}\le2^{m-1}$, and $k\le m$. This is~\eqref{eq:squarefree-reduction}. {\revisioncolor The preceding argument also gives the sharper factor $2^m\binom{m-1}{k-1}k^k/k!$ in place of $(4e)^m$.}
\end{proof}

The homogeneous squarefree specialization of~\cite[Theorem~2.7, second assertion]{LocalConstants}, together with~\cite[Theorem~2.3]{LocalConstants}, gives for $m\ge2$
\begin{equation}\label{eq:sq-bridge}
\chi_{\mon}(\cP_{m,2}(X))\le e2^m\kappa^m\lambda(\cP_{m-1,2}(X)).
\end{equation}
Indeed, $\Lambda_T(m,N)^\flat=\Lambda_T(m-1,N)$, and the monomial projection used in that theorem has norm at most $\kappa^m$. For $m=1$ the corresponding inequality is elementary.

\begin{theorem}[Support-size bridge]\label{thm:support-bridge}
For every integer $q\ge2$ there exists $C_q\ge1$ such that, for every $N$-dimensional complex Banach lattice $X$ and $1\le d\le N$,
\begin{equation}\label{eq:support-unconditional}
\chi_{\mon}(\cP_{d,2}(X))\le\chi_{\mon}(\cB_{d,q}(X))\le C_q^d\chi_{\mon}(\cP_{d,2}(X)),
\end{equation}
\begin{equation}\label{eq:support-gl}
\gl(\cB_{d,q}(X))\le C_q^d\lambda(\cP_{d-1,2}(X)).
\end{equation}
\end{theorem}
\begin{proof}
The squarefree monomials form a subbasis of $\cB_{d,q}(X)$, which gives the first inequality in~\eqref{eq:support-unconditional}. For the reverse inequality, let
\[
P(z)=\sum_{m=d}^{(q-1)d}P_m(z)\in\cB_{d,q}(X)
\]
be its decomposition by ordinary homogeneous degree. Scalar rotation averaging gives $\norm{P_m}\le\norm P$; this contraction is also recorded in~\cite[Proposition 2.2]{LocalConstants}. Since $P_m\in\cP_m(X)\cap\cB_{d,\infty}(X)$, Lemma~\ref{lem:squarefree} implies, for every $z\in B_X$,
\begin{align*}
\sum_{\substack{\alpha\in\{0,\ldots,q-1\}^N\\|\supp\alpha|=d}}|a_\alpha z^\alpha|
&\le\sum_{m=d}^{(q-1)d}(4e)^m\chi_{\mon}(\cP_{d,2}(X))\norm{P_m}\le C_q^d\chi_{\mon}(\cP_{d,2}(X))\norm P.
\end{align*}
This proves the second inequality in~\eqref{eq:support-unconditional}.

Finally,~\eqref{eq:gl-chain} (from~\cite[Theorem 2.5]{LocalConstants}) and~\eqref{eq:sq-bridge} (from~\cite[Theorems 2.7 and 2.3]{LocalConstants}) give
\begin{align*}
\gl(\cB_{d,q}(X))&\le\chi_{\mon}(\cB_{d,q}(X))\\
&\le C_q^d\chi_{\mon}(\cP_{d,2}(X))\\
&\le C_q^d\,e2^d\kappa^d\lambda(\cP_{d-1,2}(X)).
\end{align*}
For $d=1$ the last estimate follows directly since the squarefree linear space has $\chi_{\mon}=1$ and $\lambda(\cP_{0,2}(X))=1$. Absorbing the numerical factors into the exponential base proves~\eqref{eq:support-gl}.
\end{proof}

In particular, projecting the support-$(d-1)$ space contractively onto its ordinary-degree-$(d-1)$ part (which is $\cP_{d-1,2}(X)$) and using~\eqref{eq:ideal-projection} also gives
\[
\gl(\cB_{d,q}(X))\le C_q^d\lambda(\cB_{d-1,q}(X)).
\]
By the chain~\eqref{eq:gl-chain}, whose degree parameter for $\cB_{d,q}(X)$ is $(q-1)d$, each of $\gl$, $\chi$, and $\chi_{\mon}$ for $\cB_{d,q}(X)$ is comparable to $\chi_{\mon}(\cP_{d,2}(X))$ up to a factor $C_q^d$.

\section{Local invariants}\label{sec:local}
We separate the squarefree input from a projection estimate that works for a larger class of Banach lattices. This also avoids treating different exponent patterns individually.

\subsection{Squarefree benchmarks from the literature}
\begin{lemma}[Squarefree asymptotics]\label{lem:squarefree-benchmarks}
For $1\le p\le\infty$ and $1\le d\le n$, with $\vartheta_p=\min\{1/p',1/2\}$, there is $C_p\ge1$ such that
\begin{align}
\lambda(\cP_{d,2}(\ell_p^n))&\asymp_{p}^{d}(n/d)^{d\vartheta_p},\label{eq:known-squarefree}\\
\chi_{\mon}(\cP_{d,2}(\ell_p^n))&\asymp_{p}^{d}(n/d)^{(d-1)\vartheta_p}.\label{eq:known-squarefree-chi}
\end{align}
\end{lemma}
\begin{proof}
For $2\le p\le\infty$, these are~\cite[Theorem~2.16, formulas (18)--(19)]{LocalConstants}, with $J_d=\Lambda_T(d,n)$. {\revisioncolor Since $d\le n$, replacing $1+n/d$ by $n/d$ changes the exponential base only.}

\begingroup\revisioncolor
For $1<p<2$, the lower bound in~\eqref{eq:known-squarefree-chi} follows from~\cite[Proposition~2.25]{LocalConstants}, applied to $X=\ell_p$ and the squarefree index set. The fundamental function is $n^{1/p}$ and the embedding $\ell_p^n\to\ell_p^n$ has norm one. For the upper projection bound, the coefficient-functional estimate and the projection argument of~\cite[Lemma~2.17 and Theorem~2.18]{LocalConstants} give
\[
\begin{aligned}
\lambda(\cP_{d,2}(\ell_p^n))
&\le d^{d/p}\sup_{z\in B_{\ell_p^n}}\sum_{|S|=d}\prod_{j\in S}|z_j|\le \frac{d^{d/p}n^{d/p'}}{d!}
\le e^d(n/d)^{d/p'}.
\end{aligned}
\]
Here $\sup_{z\in B_{\ell_p^n}}|z^S|=d^{-d/p}$ and $\|z\|_1\le n^{1/p'}$. The upper bound in~\eqref{eq:known-squarefree-chi} follows from~\eqref{eq:sq-bridge} at level $d$, using the projection upper bound at level $d-1$ (for $d=1$, the monomial unconditionality constant is one). For $d<n$, apply~\eqref{eq:sq-bridge} at level $d+1$ and the lower unconditionality estimate at that level to obtain
\[
\lambda(\cP_{d,2}(\ell_p^n))\ge C_p^{-d}(n/d)^{d/p'},
\]
after changing the exponential base. For $d=n$, this lower bound follows from $\lambda\ge1$. This proves both estimates for $1<p<2$.
\endgroup

For $p=1$, the coefficient-functional inequality~\cite[Lemma~2.17]{LocalConstants} implies $|a_S|\le d^d\norm P$ for a squarefree monomial of degree $d$. Therefore
\[
\sum_{|S|=d}|a_Sz_S|\le d^d\norm P\sum_{|S|=d}\prod_{j\in S}|z_j|
\le(d^d/d!)\norm P\le e^d\norm P
\quad(z\in B_{\ell_1^n}).
\]
This gives the upper bound for $\chi_{\mon}$, and the same coefficient-functional method combined with~\cite[Theorem~2.18]{LocalConstants} bounds $\lambda$ by $e^d$. Both constants are at least one, as required because $\vartheta_1=0$.
\end{proof}

\subsection{A support-sensitive projection bound}
For $1\le r\le\infty$ and $a\ge1$, consider the following conditions on $X=(\C^n,\norm\cdot_X)$, where $z^*$ is the decreasing rearrangement of $(|z_j|)$:
\begin{equation}\label{eq:geometry-G}
\begin{aligned}
z_j^*&\le a j^{-1/r}&& (z\in B_X),\\
\norm{\mathbf1_S}_X&\le a|S|^{1/r}&& (S\subset[n]),\\
\norm z_1&\le a n^{1/r'}&& (z\in B_X).
\end{aligned}
\end{equation}
Here $j^{-1/\infty}=1$ and $\mathbf1_S$ denotes the indicator vector. The standard $\ell_r^n$ norm satisfies these conditions with $a=1$.

For a multiindex $\alpha$, put
\[
c_X(\alpha)=\bigl(\sup_{z\in B_X}|z^\alpha|\bigr)^{-1}.
\]
The coefficient-functional estimate~\cite[Lemma~2.17]{LocalConstants} and the Hahn--Banach projection argument~\cite[Theorem~2.18]{LocalConstants} yield, for any finite monomial set $J$,
\begin{equation}\label{eq:projection-profile}
\lambda(\cP_J(X))\le\sup_{z\in B_X}\sum_{\alpha\in J}c_X(\alpha)|z^\alpha|.
\end{equation}

\begin{lemma}[Pointwise support estimate]\label{lem:pointwise-support}
Assume~\eqref{eq:geometry-G}. Fix {\revisioncolor an integer $q\ge2$} and let $\alpha\in\{0,\ldots,q-1\}^n$ have support $S$ of size $L\ge1$. Then, for $z\in B_X$,
\begin{equation}\label{eq:pointwise-support}
c_X(\alpha)|z^\alpha|\le C_{q,a}^{L}L^{L/r}\prod_{j\in S}|z_j|.
\end{equation}
Consequently, if $J\subset\{0,\ldots,q-1\}^n$ and $\mathcal L(J)=\{|\supp\alpha|:\alpha\in J\}$, then
\begin{equation}\label{eq:geometric-projection}
\lambda(\cP_J(X))\le 1_{\{0\in J\}}+
\sum_{L\in\mathcal L(J)\setminus\{0\}}C_{q,a}^{L}(n/L)^{L/r'}.
\end{equation}
\end{lemma}
\begin{proof}
The vector $\mathbf1_S/(aL^{1/r})$ belongs to $B_X$; thus $c_X(\alpha)\le(aL^{1/r})^{|\alpha|}$. Write $S=\{i_1,\ldots,i_L\}$ with $|z_{i_1}|\ge\cdots\ge|z_{i_L}|$. The first condition in~\eqref{eq:geometry-G} implies
\[
L^{1/r}|z_{i_j}|\le a(L/j)^{1/r}\qquad(1\le j\le L).
\]
Extract one power of every occupied variable. Since $0\le\alpha_{i_j}-1\le q-2$, the other factors satisfy
\begin{align*}
c_X(\alpha)|z^\alpha|
&\le (aL^{1/r})^L\prod_{j\in S}|z_j|
\prod_{h=1}^L(aL^{1/r}|z_{i_h}|)^{\alpha_{i_h}-1}\\
&\le a^{(2q-3)L}L^{L/r}\bigl(L^L/L!\bigr)^{(q-2)/r}\prod_{j\in S}|z_j|\\
&\le C_{q,a}^L L^{L/r}\prod_{j\in S}|z_j|.
\end{align*}
{\revisioncolor For~\eqref{eq:pointwise-support} one may take $C_{q,a}=a^{2q-3}e^{q-2}$, since $1/r\le1$ and $L!\ge(L/e)^L$. In what follows the base $C_{q,a}$ may be enlarged.} For any fixed $L$-element support there are at most $(q-1)^L$ exponent patterns. Using $e_L(|z|)\le\norm z_1^L/L!$, the third condition in~\eqref{eq:geometry-G}, and $L!\ge(L/e)^L$, we obtain
\[
\sum_{\substack{\alpha\in J\\|\supp\alpha|=L}}c_X(\alpha)|z^\alpha|
\le C_{q,a}^L L^{L/r}\,e_L(|z|)
\le C_{q,a}^L (n/L)^{L/r'}.
\]
Summing over support sizes and applying~\eqref{eq:projection-profile} proves~\eqref{eq:geometric-projection}.
\end{proof}

\begin{proposition}[Uniform upper estimates]\label{prop:general-upper}
Let {\revisioncolor $q\ge2$ be an integer}, $1\le d\le n$, and let $X$ satisfy~\eqref{eq:geometry-G}. Write $\vartheta_r=\min\{1/r',1/2\}$. For each of the four spaces
\[
E\in\{\cP_{d,q}(X),\cB_{d,q}(X),\cP_{\le d,q}(X),\cB_{\le d,q}(X)\},
\]
\begin{equation}\label{eq:general-upper}
\lambda(E)\le C_{q,a}^{d}(n/d)^{d\vartheta_r}.
\end{equation}
\end{proposition}
\begin{proof}
For $1\le r<2$, every monomial in these four spaces has support size at most $d$. Apply~\eqref{eq:geometric-projection} and the elementary bound
\[
(n/L)^{L\vartheta_r}\le e^{d\vartheta_r/e}(n/d)^{d\vartheta_r}
\qquad(1\le L\le d\le n),
\]
which follows on writing $L=td$ and using $-t\log t\le1/e$. The sum of at most $d+1$ terms is absorbed into the exponential base. For $r\ge2$, Kadets--Snobar~\cite{KadetsSnobar} gives $\lambda(E)\le\sqrt{\dim E}$. Counting the possible monomials by support size (at most $(q-1)^L\binom nL$ for each $L$) gives $\dim E\le C_q^{2d}(n/d)^d$, hence~\eqref{eq:general-upper}.
\end{proof}

\subsection{Exact levels on \texorpdfstring{$\ell_p^n$}{ell-p}}
\begin{theorem}[Ordinary-degree and support-size exact levels]\label{thm:exact-levels}
For {\revisioncolor finite integers $q\ge2$}, $1\le p\le\infty$, and $1\le d\le n$, each of the two spaces $E=\cP_{d,q}(\ell_p^n)$ and $E=\cB_{d,q}(\ell_p^n)$ satisfies
\begin{equation}\label{eq:exact-levels}
\lambda(E)\asymp_{p,q}^d(n/d)^{d\vartheta_p},\qquad
\gl(E)\asymp_{p,q}^d\chi(E)\asymp_{p,q}^d\chi_{\mon}(E)\asymp_{p,q}^d(n/d)^{(d-1)\vartheta_p}.
\end{equation}
\end{theorem}
\begin{proof}
Proposition~\ref{prop:general-upper} with $X=\ell_p^n$ gives the upper projection bounds. The squarefree degree-$d$ space is complemented in $\cP_{d,q}$ by the projection~\eqref{eq:sq-proj}, of norm at most $\kappa^d$. In $\cB_{d,q}$ it is the degree-$d$ component and hence is contractively complemented by scalar-circle averaging. The lower bounds for $\lambda$ follow from~\eqref{eq:ideal-projection} and~\eqref{eq:known-squarefree}.

For unconditionality, the squarefree monomials form a subbasis in both spaces, so~\eqref{eq:known-squarefree-chi} gives the lower bound for $\chi_{\mon}$. For the upper bound, apply the ordinary-degree bridge (Theorem~\ref{thm:ordinary-bridge}) or the support-size bridge (Theorem~\ref{thm:support-bridge}), followed by Proposition~\ref{prop:general-upper} at level $d-1$ and the comparison~\eqref{eq:gl-chain}. For $d\ge2$ this yields
\[
\chi_{\mon}(E)\le C_{p,q}^d(n/(d-1))^{(d-1)\vartheta_p}
\le C_{p,q}^d(n/d)^{(d-1)\vartheta_p}.
\]
For $d=1$, the two bridges give an upper bound depending only on $q$. {\revisioncolor For the Gordon--Lewis lower bound,~\eqref{eq:gl-chain} gives $\gl(E)\ge2^{-M}\chi_{\mon}(E)$, where $M=d$ for ordinary degree and $M\le(q-1)d$ for support size. Combining this with the squarefree lower bound gives $\gl(E)\ge C_{p,q}^{-d}(n/d)^{(d-1)\vartheta_p}$. The remaining bounds follow from $\gl(E)\le\chi(E)\le\chi_{\mon}(E)$.}
\end{proof}

\subsection{Sums of levels}
The exact-level estimates do not pass automatically to a sum, since its individual pieces may have substantially larger norms than the sum. We use bounded projections onto the levels. Ordinary degree is recovered by one circle action; support size can instead be encoded by coordinate erasures.
\begin{lemma}[Level projections]\label{lem:level-projections}
Let $X=(\C^n,\norm\cdot)$ be a complex Banach lattice, and let $0\le k\le d$. The canonical projection $\cP_{\le d,q}(X)\to\cP_{k,q}(X)$ is contractive. There is a universal $A\ge1$ such that the canonical support-level projection
\[
\cB_{\le d,q}(X)\longrightarrow\cB_{k,q}(X)
\]
has norm at most $A^d$. Both assertions also hold for $q=\infty$, on polynomials with finitely many terms.
\end{lemma}
\begin{proof}
The first assertion follows by averaging $P(\omega z)$ over $\omega\in\T$ against the factor {\revisioncolor $\overline{\omega}^{\,k}$}. For the second, let $E_j$ set the $j$th coordinate to zero. This is a contraction, and so is
\[
S_t=\prod_{j=1}^n\bigl(tI+(1-t)E_j\bigr),\qquad0\le t\le1.
\]
If $P=P_0+\cdots+P_d$ is the decomposition by support size, then
\[
S_tP=P_0+tP_1+\cdots+t^dP_d,\qquad\norm{S_tP}\le\norm P.
\]

The case $d=0$ is immediate; assume $d\ge1$. {\revisioncolor We now adapt the scalar-polynomial reduction used in~\cite[Proposition~2.10 and Remark~2.11]{SupportSensitive}. There the operators $E_j$ average over a coordinate of the torus (or the finite cyclic group); here they set a coordinate to zero on $B_X$.} Both are contractions, and the displayed identity gives the same scalar-polynomial reduction. More explicitly, for $h(t)=\sum_{k=0}^d b_k t^k$, the Lagrange formula at $t_j=j/d$, $0\le j\le d$, shows that
\[
|b_k|\le \|h\|_{C([0,1])}
\sum_{j=0}^d\frac{2^d d^d}{j!(d-j)!}
=\|h\|_{C([0,1])}\frac{4^d d^d}{d!}
\le (4e)^d\|h\|_{C([0,1])}.
\]
Indeed, the denominator of the $j$th Lagrange polynomial has modulus $d^{-d}j!(d-j)!$, and the coefficient $\ell_1$-norm of its numerator is at most $2^d$.
Applying this bound pointwise to $t\mapsto S_tP(z)$ and then taking the supremum over $z\in B_X$ proves the assertion, with $A=4e$.
\end{proof}

The construction is insensitive to the sizes of the positive exponents: the factor $tI+(1-t)E_j$ multiplies a monomial by $t$ if it uses coordinate $j$ and by $1$ otherwise. Thus the product records exactly its support size.

\begin{theorem}[Low levels]\label{thm:low-levels}
Let {\revisioncolor $q\ge2$ be a finite integer}, $1\le p\le\infty$, and $1\le d\le n$.
If $E$ is either $\cP_{\le d,q}(\ell_p^n)$ or
$\cB_{\le d,q}(\ell_p^n)$, then
\[
\lambda(E)\asymp_{p,q}^{d}
\left(\frac nd\right)^{d\vtheta_p},\quad
\gl(E)\asymp_{p,q}^{d}\chi(E)
\asymp_{p,q}^{d}\chi_{\mon}(E)
\asymp_{p,q}^{d}\left(\frac nd\right)^{(d-1)\vtheta_p}.
\]
\end{theorem}
\begin{proof}
Let $E_k$ denote the $k$th level of either model, let $J_k$ be its inclusion into the sum $E_{\le d}$, and let $Q_k$ be the corresponding level projection. Then
\[
\id_{E_{\le d}}=\sum_{k=0}^dJ_kQ_k.
\]
{\revisioncolor By the identity $\lambda(E)=\gamma_\infty(\id_E)$, the} triangle and ideal properties of $\gamma_\infty$, Lemma~\ref{lem:level-projections}, and Theorem~\ref{thm:exact-levels} imply
\[
\lambda(E_{\le d})\le A^d\sum_{k=0}^d\lambda(E_k)\le C_{p,q}^d\left(\frac nd\right)^{d\vtheta_p}.
\]
Here the summands are compared using
\[
\left(\frac nk\right)^{k\vtheta_p}\le C^d\left(\frac nd\right)^{d\vtheta_p}\qquad(1\le k\le d\le n),
\]
which follows by writing $k=td$ and observing that $t^{-td\vtheta_p}$ grows at most exponentially in $d$. The same comparison with exponents $(k-1)\vtheta_p$ and $(d-1)\vtheta_p$ controls the unconditional constants. Because the top level is $A^d$-complemented in the full sum, its projection lower bound transfers to the full sum.

For a polynomial $P=\sum_{k=0}^dP_k$, the sum of the absolute values of its monomial terms is bounded by the sum of the corresponding expressions for $P_k$. Hence
\[
\chi_{\mon}(E_{\le d})\le A^d\sum_{k=0}^d\chi_{\mon}(E_k)
\le C_{p,q}^d\left(\frac nd\right)^{(d-1)\vtheta_p}.
\]
For the reverse direction, the ideal property for a complemented subspace gives $\gl(E_d)\le A^d\gl(E_{\le d})$. Combine this with the exact-level lower bound and $\gl\le\chi\le\chi_{\mon}$.
\end{proof}

Theorem~\ref{thm:main-local} follows from Theorems~\ref{thm:exact-levels} and~\ref{thm:low-levels}.

\section{Bohr radii}\label{sec:bohr}

Throughout this section, $X=(\C^n,\norm\cdot)$ is a complex Banach lattice, and polynomial norms are taken on its unit ball $B_X$. The holomorphic Bohr radius $K(B_X,J)$ from the Introduction can equivalently be tested on finite polynomials supported in $J$. Indeed, for $f=\sum_{m\ge0}P_m\in H^\infty_J(B_X)$, its homogeneous Fej\'er means (cf.~\cite[\S~5.4]{DirichletBook}) are
\[
\sigma_M f=\sum_{m=0}^M\left(1-\frac{m}{M+1}\right)P_m.
\]
They are $J$-supported polynomials with $\norm{\sigma_M f}_\infty\le\norm f_\infty$, since the Fej\'er kernel is nonnegative and normalized and $B_X$ is invariant under scalar rotations. Their coefficient majorants increase pointwise to that of $f$; monotone convergence proves the implication from polynomial tests to holomorphic functions. The converse is immediate.

For {\revisioncolor nonempty $J\subset\Lambda(m,n)$ with $m\ge1$}, the homogeneous identity \cite[Proposition~2.28]{LocalConstants} gives
\begin{equation}\label{eq:hom-bohr}
K(\cP_J(X))
=\chi_{\mon}(\cP_J(X))^{-1/m}.
\end{equation}
Thus exponential losses in the local estimates become fixed multiplicative losses after taking the $m$th root.

For a monomial index set $J$ containing at least one nonconstant monomial, the Bohr radius is determined, up to a universal factor, by its homogeneous levels. More precisely, \cite[Theorem~2.29]{LocalConstants} gives
\begin{equation}\label{eq:building-blocks}
\frac13
\inf_{\substack{m\ge1\\J\cap\Lambda(m,n)\ne\varnothing}}
K(B_X,J\cap\Lambda(m,n))
\le K(B_X,J)\le
\inf_{\substack{m\ge1\\J\cap\Lambda(m,n)\ne\varnothing}}
K(B_X,J\cap\Lambda(m,n)).
\end{equation}

The squarefree benchmarks from Lemma~\ref{lem:squarefree-benchmarks}, together with~\eqref{eq:hom-bohr}, yield, uniformly for $1\le k\le n$,
\begin{equation}\label{eq:squarefree-bohr-scale}
K(\cP_{k,2}(\ell_p^n))
=\chi_{\mon}(\cP_{k,2}(\ell_p^n))^{-1/k}
\asymp_p\left(\frac kn\right)^{\vtheta_p(1-1/k)}.
\end{equation}

\subsection{\texorpdfstring{\rev{Squarefree characterization on Banach lattices}}{Squarefree characterization on Banach lattices}}\label{subsec:low-support}
{\revisioncolor We establish the equivalence and squarefree characterization of both restricted radii on every finite-dimensional complex Banach lattice, starting with exact support size.} Our starting point is the squarefree reduction in Lemma~\ref{lem:squarefree}, which allows arbitrarily large positive exponents in the occupied coordinates.

\begin{proposition}[Exact support size]\label{prop:exact-support-bohr}
For $1\le k\le n$ and $q\in\{2,3,\ldots\}\cup\{\infty\}$,
\[
K(\cB_{k,q}(X))\asymp\chi_{\mon}(\cP_{k,2}(X))^{-1/k},
\]
with absolute comparison constants.
\end{proposition}
\begin{proof}
Testing on the squarefree subspace and using~\eqref{eq:hom-bohr} gives the upper bound. Conversely, take a polynomial $P\in\cB_{k,q}(X)$ and decompose it by ordinary homogeneous degree, $P=\sum_{m\ge k}P_m$; the sum is finite even for $q=\infty$. Set
\[
\rho=\frac{\chi_{\mon}(\cP_{k,2}(X))^{-1/k}}{8e}.
\]
Scalar averaging gives $\norm{P_m}\le\norm P$. Lemma~\ref{lem:squarefree} therefore implies, for every $z\in B_X$,
\begin{align*}
\sum_{\substack{\alpha\\|\supp\alpha|=k}}|a_\alpha(\rho z)^\alpha|
&\le\sum_{m\ge k}\rho^m(4e)^m\chi_{\mon}(\cP_{k,2}(X))\norm{P_m}\\
&\le\norm P\sum_{m\ge k}2^{-m}\chi_{\mon}(\cP_{k,2}(X))^{1-m/k}\le\norm P.
\end{align*}
The last step uses $m\ge k$, $\chi_{\mon}\ge1$, and $\sum_{m\ge1}2^{-m}=1$. Thus $\rho$ is an admissible Bohr radius.
\end{proof}

For a sum of support levels, first fix the ordinary degree $m\ge1$. A monomial in the $m$-homogeneous part of $\cB_{\le d,q}(X)$ has support size between $1$ and $\min\{m,d\}$. This remains true with unrestricted coordinate exponents.

\begin{lemma}[Homogeneous support-block estimate]\label{lem:hom-support-block}
There is an absolute $D\ge1$ such that, whenever $\cP_m(X)\cap\cB_{\le d,q}(X)$ is nonzero,
\[
\chi_{\mon}(\cP_m(X)\cap\cB_{\le d,q}(X))
\le D^m\max_{1\le k\le\min\{m,d\}}\chi_{\mon}(\cP_{k,2}(X)).
\]
\end{lemma}
\begin{proof}
Let $P\in\cP_m(X)\cap\cB_{\le d,q}(X)$, and write $P=\sum_{k=1}^sP_k$ by support size, where $s=\min\{m,d\}$. Lemma~\ref{lem:level-projections}, applied with $s$ in place of $d$, gives $\norm{P_k}\le A^s\norm P$. Each $P_k$ belongs to $\cP_m(X)\cap\cB_{k,\infty}(X)$, so Lemma~\ref{lem:squarefree} yields, for $z\in B_X$,
\begin{align*}
\sum_{\substack{\alpha\in\N_0^n\\|\alpha|=m,\ |\supp\alpha|\le d}}|a_\alpha z^\alpha|
&\le\sum_{k=1}^s(4e)^m\chi_{\mon}(\cP_{k,2}(X))\norm{P_k}\\
&\le sA^s(4e)^m\norm P\max_{1\le k\le s}\chi_{\mon}(\cP_{k,2}(X)).
\end{align*}
Since $s\le m\le2^m$, the prefactor is bounded by $D^m$ for a universal $D$. \rev{For example, one may take $D=8eA=32e^2$.}
\end{proof}

\begingroup\revisioncolor
\begin{theorem}[Squarefree characterization of restricted Bohr radii]\label{thm:bohr-lattice}
For every $n$-dimensional complex Banach lattice $X$, $1\le d\le n$, and $q\in\{2,3,\ldots\}\cup\{\infty\}$,
\begin{equation}\label{eq:bohr-lattice-bounds}
\begin{aligned}
\frac{1}{3D}\min_{1\le k\le d}\chi_{\mon}(\cP_{k,2}(X))^{-1/k}
&\le K(\cB_{\le d,q}(X))\\
&\le K(\cP_{\le d,q}(X))\\
&\le\min_{1\le k\le d}\chi_{\mon}(\cP_{k,2}(X))^{-1/k},
\end{aligned}
\end{equation}
where $D$ is the absolute constant in Lemma~\ref{lem:hom-support-block}. In particular,
\[
K(\cP_{\le d,q}(X))\asymp K(\cB_{\le d,q}(X))\asymp
\min_{1\le k\le d}\chi_{\mon}(\cP_{k,2}(X))^{-1/k},
\]
with absolute comparison constants, independent of $X$, $n$, $d$, and $q$.
\end{theorem}
\begin{proof}
For every $1\le k\le d$, the inclusions
\[
\cP_{k,2}(X)\subseteq\cP_{\le d,q}(X)\subseteq\cB_{\le d,q}(X)
\]
and the monotonicity of the Bohr radius, together with~\eqref{eq:hom-bohr}, give the two upper inequalities in~\eqref{eq:bohr-lattice-bounds}.
For the lower bound, Lemma~\ref{lem:hom-support-block} and~\eqref{eq:hom-bohr} imply that every nonempty $m$-homogeneous component of $\cB_{\le d,q}(X)$ has Bohr radius at least
\[
\frac1D\min_{1\le k\le\min\{m,d\}}\chi_{\mon}(\cP_{k,2}(X))^{-1/m}
\ge\frac1D\min_{1\le k\le d}\chi_{\mon}(\cP_{k,2}(X))^{-1/k}.
\]
Indeed, $k\le m$ and every monomial unconditional constant is at least one. Applying the building-block inequality~\eqref{eq:building-blocks} gives the lower bound for $K(\cB_{\le d,q}(X))$. For $q=\infty$, the argument applies to every finite ordinary-degree cutoff, with bounds independent of the cutoff. The reduction to finite polynomials at the beginning of this section then completes the proof.
\end{proof}
\endgroup

\subsection{\texorpdfstring{\rev{Applications to $\ell_p^n$}}{Applications to ell-p}}

\begingroup\revisioncolor
Combining the general squarefree characterization in Theorem~\ref{thm:bohr-lattice} with the squarefree benchmarks~\eqref{eq:squarefree-bohr-scale}, we obtain the restricted Bohr radii on the entire $\ell_p$-scale.

\begin{corollary}\label{thm:ordinary-bohr}
For $q\in\{2,3,\ldots\}\cup\{\infty\}$, $1\le p\le\infty$, and $1\le d\le n$,
\[
K(\cP_{\le d,q}(\ell_p^n))\asymp_p K(\cB_{\le d,q}(\ell_p^n))\asymp_p
\min_{1\le k\le d}\left(\frac{k}{n}\right)^{\vtheta_p(1-1/k)}.
\]
The comparison constants depend only on $p$, and in particular are independent of $q$.
\end{corollary}
\begin{proof}
Combine Theorem~\ref{thm:bohr-lattice} with~\eqref{eq:squarefree-bohr-scale}.
\end{proof}

This proves Theorem~\ref{thm:main-bohr}. The same substitution in Proposition~\ref{prop:exact-support-bohr} yields
\[
K(\cB_{k,q}(\ell_p^n))\asymp_p\left(\frac kn\right)^{\vtheta_p(1-1/k)},
\]
again allowing $q=\infty$.
\endgroup

\subsection{The logarithmic transition}
Assume $n\ge3$ and $\vtheta_p>0$. For real $1\le t\le n$ let
\[
\rho_n(t)=\left(\frac tn\right)^{1-1/t}.
\]
Direct differentiation gives
\[
\frac{d}{dt}\log\rho_n(t)=\frac{t-1+\log(t/n)}{t^2}.
\]
The numerator is strictly increasing and vanishes at the unique solution $t_n$ of
\[
t_n+\log t_n=\log n+1,\qquad t_n=\log n-\log\log n+O(1).
\]
{\revisioncolor Equivalently, $t_n=W(en)$, where $W$ is the positive real branch of the Lambert $W$-function.} To obtain the second relation, first note that the solution is of order $\log n$, so $\log t_n=\log\log n+O(1)$; substituting into the defining equation gives the refinement.

An integer minimizer $k_n$ of $\rho_n(k)$, $1\le k\le n$, belongs to $\{\lfloor t_n\rfloor,\lceil t_n\rceil\}$. At the critical point, $\log(t_n/n)=1-t_n$, hence
\[
\rho_n(t_n)=\frac{t_n}{n}\exp\left(1-\frac1{t_n}\right)\asymp\frac{\log n}{n}.
\]
Passing to this integer changes the comparison by at most a universal factor. Before the minimizing integer, $\rho_n$ is decreasing; beyond it the minimum over $1\le k\le d$ remains at $k_n$. Thus, uniformly in $d$,
\begin{equation}\label{eq:transition}
\min_{1\le k\le d}\left(\frac kn\right)^{\vtheta_p(1-1/k)}\asymp
\begin{cases}
(d/n)^{\vtheta_p(1-1/d)},&1\le d\le k_n,\\
(\log n/n)^{\vtheta_p},&k_n\le d\le n.
\end{cases}
\end{equation}
The comparison constants can be chosen uniformly for $0<\vtheta_p\le1/2$. If $p=1$, then $\vtheta_p=0$ and the minimum is $1$ for every $n$ and $d$. When $p=\infty$ and $d\ge k_n$,~\eqref{eq:transition} recovers the classical polydisc scale. For $1<p<2$ {\revisioncolor the minimizing index of the comparison expression is the same, although the full-ball scale is $(\log n/n)^{1/p'}$}: multiplying $\log\rho_n(k)$ by the positive factor $\vtheta_p$ does not change the minimizing index.

{\revisioncolor The integer $k_n$ minimizes the explicit comparison expression, not necessarily the actual restricted radii. Indeed, for any fixed $c>0$, $k=\max\{1,\lfloor c\log n\rfloor\}$ satisfies $k\asymp_c\log n$ and $(n/k)^{1/k}\asymp_c1$ as $n\to\infty$. Hence the full-ball order is attained whenever $d\ge c\log n$ and $d\le n$, with constants allowed to depend on $c$.}

\subsection{A distinction from finite-group norms}

At $p=\infty$, analytic polynomial norms on
$B_{\ell_\infty^n}$ equal torus suprema.
For finite $q$, the support-sensitive Remez
theorem~{\revisioncolor
\cite[Theorem~2.2]{SupportSensitive}}
compares this norm with the supremum over the $q$th
roots of unity, with a factor $(C\log q)^d$ for
polynomials of support size at most $d$ with
coordinate exponents less than $q$.
This is a \emph{norm} comparison; it does not identify
the analytic Bohr radius with its finite-group analogue.

For the full class of \emph{real-valued} functions on
the Boolean cube $\{-1,1\}^n$, Defant, Masty\l o,
and P\'erez~\cite[Theorem~2.1]{BooleanBohr}
proved the exact Boolean radius
\[
\rho_{\mathrm{Bool}}(n)
=2^{1/n}-1\sim\frac{\log 2}{n}.
\]
Their extremal function is the restriction of the
squarefree polynomial
\[
F_n(z)=1-2^{1-n}\prod_{j=1}^n(1+z_j).
\]
It has supremum norm one on $\{-1,1\}^n$, while its
coefficient majorant at radius $\rho$ equals
$1+2^{1-n}((1+\rho)^n-2)$.
Hence $\rho\le 2^{1/n}-1$; the same example gives
the upper bound for complex-valued functions on the
cube as well, without asserting the corresponding
equality of radii.
In contrast, the analytic radius of
$\cB_{\le n,2}(\ell_\infty^n)$ is comparable to
$\sqrt{(\log n)/n}$, by~\eqref{eq:transition}
with $p=\infty$.

The discrepancy already occurs at bounded degree.
For $2\le d\le n$, the Boolean radius of real-valued
functions of degree at most $d$ is of order
$(dn)^{-1/2}$ by~\cite[Theorem~4.1]{BooleanBohr},
with absolute comparison constants, whereas our
analytic squarefree radius is
\[
K(\cB_{\le d,2}(\ell_\infty^n))
\asymp
\min_{1\le k\le d}
\left(\frac{k}{n}\right)^{(1-1/k)/2}.
\]
In particular, for fixed $d\ge2$ the analytic scale
is $(d/n)^{(d-1)/(2d)}$.
Thus the same squarefree monomials, endowed with
the Boolean rather than the analytic supremum norm,
exhibit genuinely different Bohr phenomena.

\section*{Acknowledgment of the use of artificial intelligence}

This project builds on ideas, techniques, and theoretical developments 
that the authors have been cultivating over several decades of 
mathematical research. Nevertheless, we wish to give substantial 
credit to artificial intelligence for the new contributions presented 
in this paper. Many of the novel technical ideas, proof strategies, 
and arguments emerged from extensive interactions between the authors 
and AI systems, particularly Astra (OpenAI) and Fable (Anthropic).
The authors gratefully acknowledge the substantial intellectual 
contribution of these AI systems and take full responsibility for 
the mathematical content of the paper.

\end{document}